\documentclass[11pt]{article}
\usepackage[a4paper,margin=26mm]{geometry}
\usepackage{amsmath,amssymb,amsthm,mathtools,booktabs,array,microtype}

\newtheorem{theorem}{Theorem}[section]
\newtheorem{lemma}[theorem]{Lemma}
\newtheorem{definition}[theorem]{Definition}
\newtheorem{corollary}[theorem]{Corollary}
\newtheorem{proposition}[theorem]{Proposition}
\numberwithin{equation}{section}
\newcommand{\R}{\mathbb R}
\newcommand{\C}{\mathbb C}
\newcommand{\E}{\mathbb E}
\newcommand{\ii}{\mathrm i}
\newcommand{\dd}{\mathrm d}
\newcommand{\eps}{\varepsilon}
\newcommand{\sym}{\operatorname{Sym}}
\newcommand{\tr}{\operatorname{Tr}}
\newcommand{\re}{\operatorname{Re}}
\newcommand{\im}{\operatorname{Im}}
\newcommand{\op}{\mathrm{op}}
\newcommand{\Q}{\mathcal Q}

\newcommand{\calD}{\mathcal D}
\newcommand{\bH}{\boldsymbol H}
\newcommand{\bJ}{\boldsymbol J}
\newcommand{\bn}{\boldsymbol n}

\title{{\Large {Lee--Yang Circle  Theorem for the $O(D)$ Model}}}
\author{Dang-Zheng Liu\\
School of Mathematical Sciences\\
 University of Science and Technology of China\\
 \texttt{dzliu@ustc.edu.cn}}
\date{}
 
\begin{document}
\maketitle

\begin{abstract}
\noindent 
We prove, for every \(D\ge2\), a Lee--Yang circle theorem for the \(O(D)\) model on arbitrary finite graphs, thereby resolving Simon's open problem.
   \end{abstract}

\noindent{\small\textit{Keywords.} Lee--Yang circle theorem, $D$-vector  model, conic stability, hyperbolic polynomials.\par}
\noindent{\small\textit{2020 MSC.}  82B20; 30C15.\par}

\section{Introduction}\label{sec:intro}

Let $G=(V,E)$ be a finite simple graph with $N=|V|\ge 1$ vertices.
For an integer $D\ge 1$, let $\omega_D$ be the uniform probability
measure on $S^{D-1}=\{s\in\R^D:\|s\|_2=1\}$. At each vertex $x$, 
we place a spin $\sigma_x\in S^{D-1}$ and assign a  field
$H_x=(H_x^1,H_x^\perp)\in\C\times\C^{D-1}$.  Each edge carries ferromagnetic couplings  $J_{xy}=J_{yx}\ge 0$.  
The classical $O(D)$ model,  or  isotropic classical $D$-vector rotor  model,   
  on   $G$ is defined via the Gibbs measure 
 \begin{equation}\label{eq:gibbs}
\frac{1}{ Z_G(\bH)}
 \exp\!\bigg(\sum_{\{x,y\}\in E}J_{xy}\,\sigma_x\cdot\sigma_y
              +\sum_{x\in V}H_x\cdot\sigma_x\bigg) \prod_{x\in V}\omega_D(\dd\sigma_x),
\end{equation}
where the partition function   is given by 
\begin{equation}\label{eq:partition}
 Z_G(\bH)=
 \int_{(S^{D-1})^V}\!
 \exp\!\bigg(\sum_{\{x,y\}\in E}J_{xy}\,\sigma_x\cdot\sigma_y
              +\sum_{x\in V}H_x\cdot\sigma_x\bigg)
 \prod_{x\in V}\omega_D(\dd\sigma_x).
\end{equation}
This model was developed by Stanley \cite{Stanley68} and recovers several
fundamental models in statistical physics: the Ising model (\(D=1\)), the
\(XY\)/planar rotor model (\(D=2\)), and the Heisenberg model (\(D=3\)).
For \(D=4\) and beyond, it describes classical spins on higher-dimensional
spheres; such models are essential for theoretical analyses such as the
\(1/D\) expansion and the study of universal critical behavior.

\subsection{Background}\label{sec:background} 

In 1952, Yang and Lee \cite{YL52} asked how a singularity can arise
in the thermodynamic limit when every finite system has a positive
partition function at real fields. Put $e_1=(1,0,\ldots,0)$ and write
$Z_G(h)=Z_G((he_1)_{x\in V})$ for a uniform field. For Ising spins,
grouping configurations by the number $k$ of negative spins gives
\begin{equation}\label{eq:ising-circle}
 Z_G(h)=e^{Nh}P_G(e^{-2h}),\qquad
 P_G(z)=\sum_{k=0}^N a_k z^k,\qquad a_k>0,
\end{equation}
where $a_k$ is the total zero-field weight of that group. Lee and Yang \cite{LY} proved that every zero
of $P_G$ lies on the unit circle. Since $|e^{-2h}|=e^{-2\operatorname{Re}h}$,
this is equivalent to saying that every zero of $Z_G(h)$ is purely
imaginary.

\ifdefined\LYIntroStandalone\newpage\fi
If $Z_G(h)$ has no zeros in the right half-plane, we can choose an
analytic branch of $N^{-1}\log Z_G(h)$
that is real for $h>0$. With suitable bounds uniform in the volume,
one can pass analyticity to the limiting pressure
\cite{FriedliVelenik18,SimonBook}. A related question is how close
the zeros come to the origin. For the nearest-neighbor Ising model on
finite subsets $\Lambda\subset\mathbb Z^d$ with free boundary conditions
and $J_{xy}=\beta$, let $r_1(\Lambda,\beta)$ be the modulus of the
nearest zero. Camia, Jiang and Newman \cite{CamiaJiangNewman23}
showed that $r_1$ is nonincreasing in each coupling. Jiang and
Newman \cite{JN24} proved that, as $\Lambda\uparrow\mathbb Z^d$,
$r_1(\Lambda,\beta)$ decreases to the radius of analyticity of the
infinite-volume pressure at $h=0$.

At high temperature the limiting zeros thus leave a gap around
the origin on the imaginary axis. How they accumulate at the ends
of this gap determines the \emph{Yang--Lee edge singularity}
\cite{Fisher78,Cardy24}. For the Curie--Weiss model, Kabluchko
\cite{Kabluchko25} determined the limiting distribution of the zeros.
The magnetization representation also allows one to study weak
limits. By Newman and Wu
\cite{NewmanWu19}, a weak limit of
rescaled zero-field magnetizations of Lee--Yang type is again of
Lee--Yang type.

\paragraph{From scalar to vector spins.}
Simon and Griffiths \cite{SG73} used blocks of Ising spins to treat
a scalar field with a quartic interaction. Newman \cite{Newman}
proved a Lee--Yang theorem for generalized Ising systems.
Dunlop and Newman \cite{DN} established the theorem for the planar
rotor and the classical Heisenberg model; for the latter they used a classical limit of Asano's
quantum result \cite{Asano}. Borcea--Br{\"a}nd{\'e}n
\cite{BB08,BB1,BB2} and Ruelle \cite{Ruelle10} studied zeros of
multivariable polynomials. See also
\cite{FR,Dunlop77,Dunlop79a,Dunlop79,Ruelle71} and Simon's
accounts \cite[Sec.~VI]{Simon22}, \cite[Chapter~3]{SimonBook} for
excellent surveys.

Lieb and Sokal represented interactions by differential
operators on the fields. For interactions of the form
$\sum_{\alpha=1}^D J_{xy}^\alpha\sigma_x^\alpha\sigma_y^\alpha$,
one sufficient condition  \cite{LS}  is
\[
 J_{xy}^1\ge \sum_{\alpha=2}^D |J_{xy}^\alpha|
 \qquad\text{for every }\{x,y\}\in E.
\]
On an edge with $J_{xy}^\alpha=J_{xy}>0$ for every $\alpha$, this
reduces to $1\ge D-1$. Thus this criterion excludes positive
isotropic couplings already for $D=3$, where the theorem is known.
For $D=3$, Fr\"ohlich and Rodriguez \cite{FR} showed
that the weaker condition $J^1_{xy}\ge\max_{\alpha=2,3}|J^\alpha_{xy}|$
suffices on the field domain
$\operatorname{Re} H_x^1>|H_x^2|+|H_x^3|$.
For even $D$, Kozitsky \cite[Eq.~(1.2) and Theorem~2.4]{Koz26}
stated a result for an open chain.  

\subsection{Main result}\label{sec:result}

Simon \cite[Sec.~9.2.8, Conjecture~9.2.27, p.~570]{SimonBook}
asked whether the Lee--Yang theorem holds for isotropic classical
rotors with $D\ge 4$.   The primary goal of this paper is to prove the   theorem for any $D\ge 2$.

\begin{theorem}[Lee-Yang theorem on  finite graph]\label{th:graph}   

For every \(D\ge 2\), if 
\begin{equation}\label{eq:domain}
  \re H_x^1>\|\im H_x^\perp\|_2,\quad \forall x\in V, 
\end{equation}
then 
\begin{equation}
  Z_G(\bH)\ne0 .
\end{equation}
In particular,  all  zeros   of
\(Z_G(\{he_1\}_{x\in V})\)  in the variable \(h\)   lie on the imaginary axis.

\end{theorem}

Classical \(d\)-dimensional box lattices and complete graphs (mean-field
models) are central models in statistical mechanics; see
Section~\ref{sec:application}. As in the cases \(D=1,2,3\), for which the
Lee--Yang theorem was established in \cite{LY,DN}, the theorem has many
important applications, including the analyticity of correlation functions,
exponential decay of correlations, and a positive mass gap; see the
excellent books \cite{FriedliVelenik18,SimonBook} for more details.
Moreover, our method potentially admits further extensions, and we will
return to these applications in future work.

\subsection{Proof strategy and paper structure}\label{sec:idea}

Our strategy is to re-express the partition function as a Gaussian integral
involving Bessel functions, approximate the Bessel functions by stable
polynomials, and apply stability-preserving wave-operator semigroups.
Section~\ref{sec:test} is devoted to the quadratic criterion for conic
stability. Section~\ref{sec:graph} develops the Bessel approximation and the
Gaussian representation, and completes the proof of
Theorem~\ref{th:graph}. Section~\ref{sec:application} focuses on two
applications, one of which admits an independent proof.

This approach is related to, but different from, the stability-preserving
operator theory and conic stability framework in
\cite{BB1,BB2,CGT,JT,LS}: we characterize a second-order differential
semigroup through quadratic test forms and a local analysis at the first
multiple root of a hyperbolic polynomial. Both this criterion and our method
of establishing the Lee--Yang property may be of independent interest for
more complicated models in statistical physics; see, e.g.,
\cite[Chapters~3 and~9]{SimonBook}.

  \section{Quadratic criterion for conic stability}\label{sec:test}

\begin{definition}
Given   a nonempty open convex cone  $K\subset \R^m$ with $0\notin K$,  set \[\Omega:= \mathbb{R}^m+\ii K=\{x+\ii y:x\in \mathbb{R}^m,\ y\in K\}.\]
A    polynomial   \(p \in \mathbb{C}[z_1,\ldots,z_m]\), or a real polynomial
\(p \in \mathbb{R}[z_1,\ldots,z_m]\), 
  is said to be    \emph{\(K\)-stable},  if
\(p(z_1,\ldots,z_m) \neq 0\)
 whenever 
  \((z_1,\ldots,z_n) \in \Omega.
\)  An  operator $T$ acting on   \( \mathbb{C}[z_1,\ldots,z_n]\)   or  on $\mathbb{R}[z_1,\ldots,z_m]$ is said to  preserve $K$-stability   if for
every \(K\)-stable polynomial  $p$, the polynomial \(T(p)\) is either
\(K\)-stable or \(T(p) \equiv 0\). 

 \end{definition}

  When \(K=(0,\infty)^m\), this is the usual notion of half-plane stability. Borcea and Br\"and\'en \cite{BB1,BB2} characterized all linear operators that preserve \(K\)-stability in this setting and connected them with the Lee--Yang theorem. We use the notion of conic stability in the sense of J\"orgens and Theobald \cite{JT}, taking \(K\) to be the interior of the cone. Codenotti, Gardoll and Theobald \cite[Theorem~3.4]{CGT} proved a conic version of the Lieb--Sokal lemma.

Let $\sym_m(\R)$ be the real symmetric matrices of size $m$. For $A,B\in\sym_m(\R)$,  
define the operator $\calD_A$ and its exponential  by
\begin{equation}\label{eq:TA}
 \calD_A=\sum_{r,s=1}^m A_{rs}\frac{\partial}{\partial z_r}\frac{\partial}{\partial z_s},\qquad
 T_t^A p=e^{-t\calD_A} p
       =\sum_{\ell=0}^{\lfloor\deg p/2\rfloor}
                    \frac{(-t)^\ell}{\ell!}\calD_A^\ell  \,p.
\end{equation}
The set of test matrices is
\begin{equation} \label{eq:tests}
 \Q(K)=\{B\in\sym_m(\R):  z^\top Bz \neq 0  \text{ for } z\in \Omega   \text{ and }
  y^\top By>0        \text{ for }y\in K\}.
\end{equation} 
In particular,  for every \(B\in\Q(K)\), the quadratic form   $z^\top Bz$ is  \emph{\(K\)}-stable.

The main result of this section is the following equivalent
characterization of \(T_t^A\).

\begin{theorem}[Quadratic criterion]\label{th:criterion}
For \(A\in\sym_m(\R)\), the following statements are equivalent:
\begin{enumerate}
  \item[(1)] \label{it:C} For every \(t\ge 0\), \(T_t^A\)  preserves $K$-stability for   complex
        \(K\)-stable polynomials.
  \item[(2)]  \label{it:R} For every \(t\ge 0\),  \(T_t^A\)  preserves $K$-stability for  real   
        \(K\)-stable polynomials.
  \item[(3)]  \label{it:Q} \( \tr(AB) \ge 0\) for every \(B\in\Q(K)\).
\end{enumerate}
\end{theorem}

\subsection{Quadratic forms  and conic perturbations}\label{sec:geometry}

The following  lemma bounds the size of a test matrix in terms of its value at $e$ and a ball around $e$.

\begin{lemma}\label{le:quadratic}
A matrix $B\in\sym_m(\R)$ belongs to $\Q(K)$ if and only if $z^\top Bz>0$ for  $z\in   K$  and 
\begin{equation} \label{eq:reverse}
 (y^\top Bv)^2\ge (y^\top By)(v^\top Bv)  \quad\text{for all }  y\in K,\ v\in \mathbb{R}^m.
\end{equation}
In this case $y^\top Bv>0$ for all $y,v\in K$. Moreover, if $e^\top Be=1$ and the closed ball $\overline{\mathbb B}(e,r)$ of radius $r>0$ lies in $K$, then $\|B\|_{\op}\le r^{-2}$.
\end{lemma}

\begin{proof}
Suppose that  $z^\top Bz>0$ on $K$. For $y\in K$ and $v\in  \mathbb{R}^m$,  consider the quadratic polynomial in 
$\lambda$ defined by 
\[
 (v+\lambda y)^\top B(v+\lambda y)=(y^\top By)\lambda^2+2(y^\top Bv)\lambda+(v^\top Bv).
\]
Since  $K$ is  an open convex cone,    
stability  excludes roots with $\im\lambda>0$, while conjugation excludes those with $\im\lambda<0$. So its discriminant  gives \eqref{eq:reverse}.  
Moreover, by \eqref{eq:reverse}, for $v\in K$, $y^\top Bv$ cannot vanish.  Its sign is positive at $v=y$, therefore  the connectedness  of $K$ implies  $y^\top Bv>0$ for all $y,v\in K$.

Conversely, assume that the quadratic polynomial above has only real roots
for every \(y\in K\) and \(v\in\R^m\). Then \(\lambda=\ii\) is not a root,
and hence
\(
  (v+\ii y)^\top B(v+\ii y)\neq0.
\)
Thus the quadratic form \(z^\top Bz\) is \(K\)-stable.

Now take $\|v\|_2=1$.  By the sign  just proved and by positivity of $z^\top Bz$, we have 
\begin{align*}
 0&< e^\top B(e\pm rv)=1\pm r(e^\top Bv),\\
 0&< \tfrac12\big((e+rv)^\top B(e+rv)+(e-rv)^\top B(e-rv)\big)=1+r^2(v^\top Bv).
\end{align*}
Together with \eqref{eq:reverse},  we see from  these inequalities that   
\[
 -r^{-2}<v^\top Bv= (e^\top Be)(v^\top Bv)\le (e^\top Bv)^2<r^{-2}.
\]

This thus completes the proof.
\end{proof}


 \begin{lemma}[Uniform strict inequality]\label{le:uniform}
Let \(K_j\) be nonempty open convex cones with \(0\notin K_j\) such that
every compact subset of  the open convex cone  \(K\) is contained in \(K_j\) for all sufficiently
large \(j\). Fix \(e\in K\) and \(\eps>0\), and set
\(A_\eps=A+\eps ee^\top\). If $
  \tr(AB)\ge 0$ for every \(B\in\Q(K),
\)
then there exists \(j_0\) such that, for every \(j\ge j_0\) and every
\(B\in\Q(K_j)\),
\begin{equation}\label{eq:uniform}
  \tr(A_\eps B)\ge \frac{\eps}{2}\,(e^\top Be).
\end{equation}
\end{lemma}

\begin{proof} By contradiction,  suppose  that the assertion \eqref{eq:uniform} fails.  
Choose a subsequence  \(B_j\in\Q(K_j)\) with
\begin{equation} \label{failineq}
  \tr(A_\eps B_j)<\frac{\eps}{2}\,(e^\top B_j e).
\end{equation}
Fix \(r>0\) such that the closed ball
\(\overline{\mathbb B}(e,r)\) lies in \(K\), then
\(\overline{\mathbb B}(e,r)\subset K_j\) for all sufficiently large \(j\).
By Lemma~\ref{le:quadratic},  we have \(e^\top B_j e>0\) and  further  assume
\(
  e^\top B_j e=1
\) after scaling. 
By Lemma~\ref{le:quadratic} again, \(\|B_j\|_{\op}\le r^{-2}\). Hence, after passing to a
further subsequence, without loss of  generality, we assume 
\[
  B_j\longrightarrow B,\qquad e^\top Be=1.
\]

Fix \(y\in K\) and choose \(\delta>0\) such that \(u:=y-\delta e\in K\). For
all sufficiently large \(j\), we have \(e,u,y\in K_j\). Thus
by Lemma~\ref{le:quadratic} we have   
\[
  u^\top B_j u>0,\qquad u^\top B_j e>0,
\]
from which  
\[
  y^\top B_j y
  =u^\top B_j u+2\delta(u^\top B_j e)+\delta^2
  >\delta^2.
\]
Taking  \(j\to\infty\) gives \(y^\top By\ge\delta^2>0\). Since \(y\in K\)
is arbitrary, \(z^\top Bz>0\) on \(K\). Moreover,  since \(B_j\) satisfies \eqref{eq:reverse}, its limit  \(B\) also satisfies \eqref{eq:reverse}.  By
Lemma~\ref{le:quadratic}, we conclude that \(B\in\Q(K)\).

Finally,   we  use  \(e^\top B_j e=1\)  and  take the limit in  \eqref{failineq}   to obtain   
\(
  \tr(A_\eps B)\le {\eps}/{2}.
\)
On the other hand,  since    \(B\in\Q(K)\),   the assumed condition  gives 
\(\tr(AB)\ge0\).  Hence, using \(e^\top B e=1\), 
\[
  \tr(A_\eps B)
  =\tr(AB)+\eps
  \ge\eps,
\] which contradicts \(\tr(A_\eps B)\le \eps/2\). 

Therefore, \eqref{eq:uniform} holds for all sufficiently
large \(j\).
\end{proof}

\subsection{Hyperbolicity and quadratic forms 
}\label{sec:hyper}

Following G{\aa}rding \cite{Garding}, we introduce the notion of homogeneous hyperbolic polynomials.

\begin{definition} \label{hyperdef}
Given  a finite-dimensional real vector space $U$   and a vector  $e\in U$, 
a real homogeneous polynomial $P$ of degree $n$ is hyperbolic in $e$ if $P(e)>0$ and
\(
 \lambda\longmapsto P(x+\lambda e)\) 
 has exactly  $n$ real roots, for every  $x \in U$.
It is strictly hyperbolic in $e$ if these roots are simple whenever $x\notin\R e$.
Let $\Gamma(P,e)$ be the connected component of $\{y\in U:P(y)\ne0\}$ containing $e$.
 \end{definition}

Gårding's  theorem, which plays a central role in the theory of hyperbolic
polynomials,  states the following   \cite[Theorem~2]{Garding} (see also
\cite[Section~2]{HL}): if \(P\) is hyperbolic in \(e\), then
\(\Gamma(P,e)\) is an open convex cone, \(P\) is hyperbolic in every
direction of this cone, and consequently
\begin{equation}\label{eq:garding}
  P(x+\ii y)\ne0,\qquad x\in U,\ y\in\Gamma(P,e).
\end{equation}

The directional derivative of \(P\) in the direction  \(e\) is defined by
\begin{equation}\label{eq:dirder}
  \partial_e P(x)=\left.\frac{d}{d t}P(x+te)\right|_{t=0}.
\end{equation}

\begin{lemma}[Strict approximation]\label{le:nuij}
For an integer \(k\ge 0\), let \(U\) be a \((k+1)\)-dimensional real vector space, and let
\(e\in U\).

\textbf{(i)} Among real homogeneous polynomials of degree \(n\) with
\(P(e)>0\), hyperbolicity in \(e\) is closed and strict hyperbolicity in \(e\)
is open in the topology of coefficient convergence (equivalently, uniform
convergence on compact sets).

\textbf{(ii)} Let \(\ell_1,\ldots,\ell_k\) be a basis of the linear forms
on \(U\) vanishing at \(e\). If \(P\) is hyperbolic in \(e\), then for every
integer \(j\ge1\),
\begin{equation}\label{eq:nuij}
  P_j
  =\prod_{r=1}^k
    \bigl(1+j^{-1}\ell_r\partial_e\bigr)^n P
\end{equation}
is strictly hyperbolic in \(e\), satisfies \(P_j(e)=P(e)\), and converges
coefficientwise to \(P\) as \(j\to\infty\).
\end{lemma}

\begin{proof}
For \textbf{(i)}, we prove closedness of hyperbolicity in \(e\) and openness of
strict hyperbolicity in \(e\).

For fixed \(x\in U\), the polynomial
\(\lambda\mapsto P(x+\lambda e)\) has leading coefficient \(P(e)>0\). If
\(P^{(q)}\to P\) coefficientwise as \(m\to\infty\), where each \(P^{(q)}\) is
hyperbolic in \(e\), then
\(
  P^{(q)}(x+\lambda e)\rightarrow P(x+\lambda e)
\)
as a polynomial in \(\lambda\). The continuity of roots implies that the roots
of \(P(x+\lambda e)\), counted with multiplicity, are limits of real numbers
and hence are real. Thus hyperbolicity in \(e\) is closed.

For strictness, write \(U=\R e\oplus U_0\), and let \(S(U_0)\) be the unit
sphere in \(U_0\). By translation along \(e\) and homogeneity, it suffices to
check \(x\in S(U_0)\); the case \(U_0=\{0\}\) is trivial.  For each such point  \(x\),
the \(n\) roots are distinct and real, so they lie in pairwise disjoint open
disks symmetric about the real axis, each containing exactly one root. By the
argument principle and compactness of \(S(U_0)\), a finite subcover reduces
the assertion to finitely many disks; hence, after a small coefficient
perturbation, each disk still contains exactly one root for every
\(x\in S(U_0)\). Since real polynomials have conjugate nonreal roots and each
disk is conjugation-symmetric, this root is real; moreover, it is counted
with multiplicity one, so all roots remain simple. Thus strict hyperbolicity
in \(e\) is open.

For \textbf{(ii)}, we use Nuij's perturbation argument \cite{Nuij}. Since the
\(\ell_r\) form a basis of the linear forms vanishing at \(e\),
\[
  \ell_1(x)=\cdots=\ell_k(x)=0
  \quad\Longleftrightarrow\quad
  x\in\R e.
\]
Without loss of generality, we assume \(k\ge1\), since \(U=\R e\) when \(k=0\)
and the assertion is then obvious.

Fix \(x\in U\) and set \(g(\lambda)=P(x+\lambda e)\). On the line
\(x+\R e\), we see from \(\ell_r(e)=0\) that 
\[
  \ell_r(x+\lambda e)=\ell_r(x),
  \qquad
  \partial_e P(x+\lambda e)=g'(\lambda).
\]
Hence
\[
  (1+j^{-1}\ell_r\partial_e)P(x+\lambda e)
  =g(\lambda)+c\,g'(\lambda),
  \qquad c=j^{-1}\ell_r(x).
\]
This is precisely the action \(g\mapsto g+cg'\) on the one-variable polynomial
\(g\).

Assume \(c\ne0\), and let \(\gamma\) be a root of \(g\) of multiplicity
\(s\ge1\). Writing \(g(\lambda)=(\lambda-\gamma)^s u(\lambda)\) with
\(u(\gamma)\ne0\), we obtain
\[
  (g+cg')(\lambda)
  =(\lambda-\gamma)^{s-1}
  \Big(scu(\lambda)+(\lambda-\gamma)(u(\lambda)+cu'(\lambda))\Bigr),
\]
which implies that the multiplicity of \(\gamma\) drops by \(1\). At any point
\(\lambda\) with \(g(\lambda)\ne0\), the equation \(g(\lambda)+cg'(\lambda)=0\)
is equivalent to  \(
  g'(\lambda)/g(\lambda)=-1/c.
\)
If \(\gamma_i\) are the distinct roots of \(g\) with multiplicities
\(m_i\), then
\[
  \frac{g'(\lambda)}{g(\lambda)}
  =\sum_i\frac{m_i}{\lambda-\gamma_i}
\]
is strictly decreasing between consecutive poles and takes the value
\(-1/c\) exactly once in each interval between consecutive poles and exactly
once on one of the two exterior intervals, according to the sign of \(c\).
Hence all newly created roots are real and simple. Thus each application with
\(c\ne0\) lowers the multiplicity of every old root by one and introduces only
simple real roots.

When \(x\notin\R e\), there is some \(r\) such that
\(c_r=j^{-1}\ell_r(x)\ne0\). Applying the corresponding operator at most \(n\)
times lowers the multiplicity of every root by one at each step and
introduces only simple roots; hence after at most \(n\) applications all roots
are simple. Subsequent factors preserve simplicity: for \(c=0\) the factor is
the identity, and for \(c\ne0\) the same argument gives only simple real
roots. Hence \(P_j\) is strictly hyperbolic in \(e\).

Finally, \(\ell_r(e)=0\) gives \(P_j(e)=P(e)\); \(\ell_r\partial_e\)
preserves degree on homogeneous polynomials, so \(\deg P_j=n\); and
\(j^{-1}\ell_r\partial_e\to0\) as an operator on the finite-dimensional space
of homogeneous degree-\(n\) polynomials gives \(P_j\to P\) coefficientwise as
\(j\to\infty\).
\end{proof}

 
\begin{lemma}[Quadratic form at a multiple root]\label{le:local}
With the same notation as  in
Definition~\ref{hyperdef}, let \(P\) be hyperbolic in \(e\), and let \(\Gamma=\Gamma(P,e)\). Suppose that \(\lambda=0\) is a root of exact
multiplicity \(\ell\ge2\) of the polynomial
\(\lambda\mapsto P(x+\lambda e)\), and set
\begin{equation}\label{eq:hess}
  H=\partial_e^{\,\ell-2}P,\qquad
  Q(y)=\frac{\partial_y^2 H(x)}{\partial_e^2H(x)}.
\end{equation}
Then \(\partial_e^2H(x)\ne0\), \(H(x)=0\), \(\nabla H(x)=0\), and \(Q(e)=1\).
Moreover, \(Q\) is positive on \(\Gamma\) and does not vanish on
\(U+\ii\Gamma\).
\end{lemma}

\begin{proof}
Using the multiplicity, we have    \(H(x)=\partial_eH(x)=0\) and
\(\partial_e^2H(x)=\partial_e^\ell P(x)\ne0\). If \(n=\deg P\), then
\(
 H(e)=\frac{n!}{(n-\ell+2)!}P(e)>0.
\)
Rolle's theorem gives hyperbolicity of \(H\) in \(e\). To see that
\(\Gamma\subseteq\Gamma(H,e)\), fix \(y\in\Gamma\). The roots of
\(P(y+\lambda e)\) are strictly negative. Moreover, they  equal \(-1\) at \(y=e\) and
cannot pass through zero along a path in \(\Gamma\). The same holds for the
roots of each derivative through order \(\ell-2\). In particular
\(H(y)\ne0\) throughout \(\Gamma\).

If \(\partial_vH(x)\ne0\) for some real \(v\), choose its sign so that
\(
 \partial_vH(x) / \partial_e^2 H(x)>0.
\)
For \(\epsilon\downarrow0\) Taylor's formula gives, locally uniformly in
\(\lambda\),
\[
 \frac{2H(x+\epsilon^2v+\epsilon\lambda e)}
      {\partial_e^2H(x)\,\epsilon^2}
     \longrightarrow
 \lambda^2+2\frac{\partial_vH(x)}{\partial_e^2H(x)}.
\]
The left side has only real roots. The limit has two nonreal roots,
contradicting Rouch\'e's theorem. Thus every first derivative vanishes at
\(x\). A second expansion gives, locally uniformly on $U+\ii U$,
\begin{equation}\label{eq:scaling}
 \frac{2H(x+\epsilon z)}
      {\partial_e^2H(x)\,\epsilon^2}
 \longrightarrow Q(z).
\end{equation}

By  Gårding's theorem   \cite[Theorem~2]{Garding} (see also
\cite[Section~2]{HL}),   or, equivalently,   by \eqref{eq:garding},   for \(\epsilon>0\), the left-hand side of \eqref{eq:scaling} is
nonzero on \(U+\ii\Gamma\), since \(\epsilon\Gamma=\Gamma\subseteq
\Gamma(H,e)\). As \(Q(e)=1\), Hurwitz's theorem yields the same
nonvanishing for \(Q\). Now \(Q(\ii y)=-Q(y)\ne0\) for \(y\in\Gamma\),
and connectedness gives \(Q(y)>0\). 
\end{proof}

\subsection{Proof of Theorem~\ref{th:criterion}}\label{sec:proofcrit}

 \begin{proof}[Proof of Theorem~\ref{th:criterion}] For simplicity, write \(q_B(z)=z^\top Bz\).

\paragraph{Part (1) \(\Rightarrow\)  Part (2).}
Immediate, since every real \(K\)-stable polynomial is complex \(K\)-stable.

\paragraph{Part (2) \(\Rightarrow\) Part (3).} Suppose, for contradiction, that there exists \(B\in\Q(K)\) with
\(\tr(AB)<0\). Choose \(t>0\) and
\(
  r=\sqrt{(-2t/q_B(e))\tr(AB)}>0.
\)
Then
\[
  (T_t^Aq_B)(ire)=-r^2q_B(e)-2t\tr(AB)=0,
\]
contradicting Part \((2)\). Hence  
Part  \((3)\) holds.

\paragraph{Real implication Part  (3) \(\Rightarrow\) Part (2).} 
 Let \(p\) be a real \(K\)-stable polynomial of degree \(n\).  For \(n\le1\),
\(T_t^A p=p\); hence we may assume \(n\ge2\). Assume  Part  (3) and fix
\(e\in K\). We proceed in four steps.
 
\emph{Step 1: Homogenization.}
Write \(p=\sum_{r=0}^np_r\) with \(p_r\) homogeneous of degree \(r\). Since
\(R^{-n}p(Rz)\to p_n(z)\) locally uniformly as \(R\to\infty\) and
\(R^{-n}p(Rz)\) is zero-free on \(\mathbb{R}^m+iK\), Hurwitz's theorem gives
\(p_n(y)\ne0\) on \(K\). Changing the sign of \(p\) if necessary, assume
\(p_n>0\) on \(K\). On \(U=\mathbb R\times \mathbb{R}^m\), set
\[
  P(s,x)=\sum_{r=0}^ns^{n-r}p_r(x),\qquad a=(0,e).
\]
For \(s\ne0\), \(P(s,x+\lambda e)=s^np((x+\lambda e)/s)\), and the leading
coefficient is \(p_n(e)>0\). Letting \(s\to0\) shows that \(P\) is
hyperbolic in \(a\).

\emph{Step 2: Strict approximation and flow.}
Apply the strict approximation  in Lemma \ref{le:nuij} to \(P,a\) to obtain  \(P_j\), and set
\[
  R_j(x)=P_j(0,x),\qquad K_j=\Gamma(R_j,e).
\]
Since \(R_j\to p_n\) coefficientwise and \(p_n>0\) on \(K\), every compact
\(C\subset K\) satisfies \(R_j>0\) on \(C\) for large \(j\); by connectedness
of \(K\) and \(e\in K\), this gives \(C\subset K_j\).
Fix \(\varepsilon>0\) and \(A_\varepsilon=A+\varepsilon ee^\top\). By the
uniform strict inequality in Lemma \ref{le:uniform}, for large \(j\),
\[
  \tr(A_\varepsilon B)\ge \frac{\varepsilon}{2}q_B(e), 
  \qquad B\in\Q(K_j).
\]
Fix such \(j\) and define
\[
  F_t=\exp(-ts^2\mathcal D_{A_\varepsilon})P_j.
\]
Then \(F_t\) is polynomial in \(t\), homogeneous of degree \(n\), and
\(F_t(a)=p_n(e)>0\). Whenever \(F_t\) is hyperbolic in \(a\),
\[
  F_t(0,x)=R_j(x),\qquad
  \{0\}\times K_j\subseteq\Gamma(F_t,a).
\]

\emph{Step 3: First multiple root.}
Suppose that \(F_t\) is not strictly hyperbolic in \(a\) for some \(t>0\),  and set
\[
  t_*=\inf\{t>0:F_t\text{ is not strictly hyperbolic in }a\}.
\] Otherwise, the conclusion is already true.
By closedness of hyperbolicity, the polynomial
\(F_{t_*}\) is still hyperbolic in \(a\), while strict hyperbolicity fails
there.  Therefore,  there exist
\(X_*=(s_*,x_*)\notin\mathbb R a\) and \(\ell\ge2\) such that
\[
  \partial_a^rF_{t_*}(X_*)=0\quad(0\le r<\ell),\qquad
  b=\partial_a^\ell F_{t_*}(X_*)\ne0.
\]
Also \(s_*\ne0\). Set \(H_t=\partial_a^{\ell-2}F_t\) and
\[
  B_*=\frac1b\Big(\partial_{x_r}\partial_{x_k}H_{t_*}(X_*)\Big)_{r,k=1}^m.
\]
By  Lemma \ref{le:local},  one gets from \(\{0\}\times K_j\subseteq\Gamma(F_{t_*},a)\)  that $
  B_*\in\Q(K_j)$ and $q_{B_*}(e)=1.$  
Since \(\partial_a\) commutes with \(s^2\mathcal D_{A_\varepsilon}\),
\begin{equation} \label{3eq}
  \frac{\left.\partial_tH_t(X_*)\right|_{t=t_*}}{b}
  =-s_*^2\tr(A_\varepsilon B_*)
  \le-\frac{\varepsilon s_*^2}{2}<0.
\end{equation}
Taylor expansion about \((t_*,X_*)\) gives
\[
  \frac{2H_{t_*-\rho^2}(X_*+\rho\lambda a)}{b\rho^2}
  \longrightarrow
  \lambda^2+2s_*^2\tr(A_\varepsilon B_*), 
  \qquad \rho\downarrow 0.
\]
By \eqref{3eq}, the above  right-hand  limit  has two nonreal roots. For small \(\rho>0\), the
left side has only real roots by strict hyperbolicity and Rolle's theorem.
Rouch\'e's theorem gives a contradiction. Hence every \(F_t\) is strictly
hyperbolic in \(a\).

\emph{Step 4: Removing the perturbations.}
Let \(j\to\infty\) and then \(\varepsilon\downarrow0\). By closedness of
hyperbolicity,
\(
  \widetilde P_t=e^{-ts^2\mathcal D_A}P
\)
is hyperbolic in \(a\), and \(\{0\}\times K\subseteq
\Gamma(\widetilde P_t,a)\), since on the slice \(s=0\),
\(
  \widetilde P_t(0,y)=p_n(y)>0, y\in K, 
\)  and 
 \(K\) is connected and contains \(e\).
Restricting to \(s=1\) and applying G{\aa}rding's
theorem then  gives
\[
  (T_t^Ap)(x+iy)=\widetilde P_t(1,x+iy)\ne 0,
  \qquad x\in \mathbb{R}^m,\ y\in K.
\]

After the above  four steps, we conclude that  Part (3) \(\Rightarrow\)  Part (2).

\paragraph{Complexification: Part  (3)\(\Rightarrow\) Part (1).}
Assume  Part \((3)\), and let \(f=p+\ii q\) be complex \(K\)-stable, with \(p,q\) real.
Set \(f^\#(z)=\overline{f(\bar z)}=p(z)-\ii q(z)\).

For \(x\in \mathbb{R}^m\), \(y\in K\), let \(g(\lambda)=f(x+\lambda y)\). Since \(f\) is
\(K\)-stable, every root \(\alpha\) of \(g\) satisfies \(\operatorname{Im}\alpha\le0\).
Thus  \(|\ii-\alpha|\ge|-\ii-\alpha|\), and factoring \(g\) gives
\begin{equation}\label{ab}
  |f^\#(x+\ii y)|=|g(-\ii)|\le|g(\ii)|=|f(x+\ii y)|.
\end{equation}

Put \(K'=K\times(0,\infty)\) and
\(
  L(z,w)=p(z)+wq(z)
  =\frac12\bigl((1-\ii w)f(z)+(1+\ii w)f^\#(z)\bigr).
\)
For \(z\in \mathbb{R}^m+\ii K\) and \(\operatorname{Im}w>0\),
\(
  |1-\ii w|^2-|1+\ii w|^2=4\operatorname{Im}w>0.
\)
By \eqref{ab}, \(L\) is zero-free on \(\mathbb{R}^{m+1}+\ii K'\), so \(L\) is real \(K'\)-stable.

Let \(A'=A\oplus0\), and take \(B'\in\Q(K')\) in \(2\times2\) block form with upper-left block \(B\).
 For \(z\in \mathbb{R}^m+\ii K\),
$
  q_{B'}(z,\ii\delta)\ne0$, and 
  $q_{B'}(z,\ii\delta)\longrightarrow q_B(z), \delta\downarrow0$, 
locally uniformly. By Hurwitz's theorem, either \(B=0\) or \(q_B\) is
\(K\)-stable.

In the latter case, 
evaluating at \(z=\ii y\), \(y\in K\), and letting \(\delta\downarrow0\),
we get \(q_{B'}(\ii y,\ii\delta)\to q_B(\ii y)=-q_B(y)\le0\),
hence \(q_B(y)\ge0\).  Since the  stability excludes
equality,   \(B\in\Q(K)\). Thus
\[
  B'\in\Q(K')\quad\Longrightarrow\quad
  \tr(A'B')=\tr(AB)\ge0,
\]
so \(A'\) satisfies Part \((3)\) in one higher dimension.

The real case Part \((3)\Rightarrow\) Part (2) therefore applies to \(L\). 
Since \(A'=A\oplus0\) acts only on the \(z\)-variable, \(T_t^{A'}\)
commutes with multiplication by \(w\), and hence \[
  (T_t^{A'}L)(z,w)=T_t^Ap(z)+w\,T_t^Aq(z).
\]
For \(z\in \mathbb{R}^m+\ii K\), evaluating at \(w=\ii\) gives
\[
  (T_t^Af)(z)=T_t^{A'}L(z,\ii)\ne0.
\]
Hence \(T_t^Af\) is complex \(K\)-stable, proving  Part (3) \(\Rightarrow\) Part (1).

Therefore \(
  (1)\Longrightarrow(2)\Longrightarrow(3)\Longrightarrow(1)\),
and the three conditions are equivalent.
\end{proof}

\section{The road to Lee-Yang  circle theorem}\label{sec:graph}

\subsection{Stable polynomial  approximation of Bessel functions}

Introduce the field coordinates \(\xi=(\xi_x)_{x\in V}\)  and the partition function by
\begin{equation}\label{eq:coords}  
 \xi_x=(z_x,u_x)=(\ii H_x^1,H_x^\perp),\qquad
 F_G(\xi)=Z_G\bigl((-\ii z_x,u_x)_{x\in V}\bigr).
\end{equation}
For the open Lorentz cone
\begin{equation} \label{Lcone}
 \mathcal C_D=\big\{(b,v)\in\mathbb R\times\mathbb R^{D-1}:b>\|v\|_2\big\},
\end{equation}
define  \(K_V=\mathcal C_D^V\subset W_V=(\mathbb R^D)^V\)    and the associated tube 
\[
 T_{K_V}=W_V+\ii K_V
 =\bigl\{\xi\in(\mathbb C^D)^V:
   \operatorname{Im}z_x>\|\operatorname{Im}u_x\|_2
   \text{ for all }x\in V\bigr\}.
\]
Clearly, condition \eqref{eq:domain} is equivalent to \(F_G\neq 0\) on \(T_{K_V}\).
 
When \(E=\varnothing\), we have
\begin{equation} \label{eq:empty}
F_\varnothing(\xi)=\prod_{x\in V}\Phi_D(z_x,u_x),\end{equation} where \(\Phi_D\) is defined by
\begin{equation}\label{eq:phi}
 \Phi_D(z,u)
 =\int_{S^{D-1}} e^{-\ii z\sigma^1+u\cdot\sigma^\perp}
   \,\omega_D(\dd\sigma),
 \qquad
 \sigma^\perp=(\sigma^2,\ldots,\sigma^D).
\end{equation}
This  Fourier transform  is essentially a Bessel function    \(J_\nu\) which   appears as Remark 4 in Dunlop–Newman  \cite{DN};  see the Notes in \cite[Section  3.4]{SimonBook} 
\begin{lemma}\label{le:site}
There exist real \(\mathcal C_D\)-stable polynomials \(P_M\) with  \(M\ge1\) such that  
\(P_M\)  converges  to \(\Phi_D\)   locally uniformly on \(\mathbb C^D\) and satisfies  the uniform bound
\begin{equation}\label{eq:sbound}
 |P_M(z,u)|
 \le
 \exp\!\Big(\sqrt{|z|^2+\|u\|_2^2}\Big),
 \qquad (z,u)\in\mathbb C^D.
\end{equation}
\end{lemma}

\begin{proof}
Let \(\nu=\frac{1}{2} D-1\) and denote the positive zeros of \(J_\nu\) by
\(j_{\nu,1}<j_{\nu,2}<\cdots\). Poisson's integral and the Bessel product
formula \cite[Eq.(10.9.4) and Eq.(10.21.15)]{DLMF} 
 give, for \(r\ge0\),
\begin{equation}\label{eq:bessel}
 f_D(r):=\int_{S^{D-1}}e^{r\sigma^1}\,\omega_D(\dd\sigma)
 =\frac{\int_0^\pi e^{r\cos\theta}\sin^{2\nu}\theta\,\dd\theta}
        {\int_0^\pi\sin^{2\nu}\theta\,\dd\theta}
 =\prod_{k=1}^\infty\Big(1+\frac{r^2}{j_{\nu,k}^2}\Big).
\end{equation}
The inequality   \[
 \sum_{k=1}^M\frac{1}{j_{\nu,k}^2}
 \le \prod_{k=1}^M\Big(1+ \frac{1}{j_{\nu,k}^2}\Big)-1
 \le f_D(1)-1, 
\]
yields  \(\sum_k j_{\nu,k}^{-2}<\infty\). So the polynomials
\begin{equation}\label{eq:pm}
 P_M(z,u)=\prod_{k=1}^M\Big(1-\frac{Q(z,u)}{j_{\nu,k}^2}\Big),
 \qquad Q(z,u)=z^2-u\cdot u,
\end{equation}
converge locally uniformly on \(\mathbb C^D\).

By rotation invariance, for \(t\in\mathbb R\) and \(u\in\mathbb R^{D-1}\),
\[
  \lim_{M\to\infty}P_M(\ii t,u)
  =f_D\big(\sqrt{t^2+\|u\|_2^2}\big)
  =\Phi_D(\ii t,u).
\]
For fixed \(u\in\mathbb R^{D-1}\), 
both \(\Phi_D(z,u)\) and
\(\lim_{M\to\infty}P_M(z,u)\) 
 are entire in \(z\) and agree on the imaginary axis.
 By the identity theorem for holomorphic
functions,  they agree for all \(z\in\mathbb C\). 
Applying the identity theorem successively in the components of \(u\) then extends the equality to all \((z,u)\in\mathbb C^D\).


Now let \((z,u)=(a+\ii b,c+\ii v)\in T_{\mathcal C_D}:=\mathbb R^D+\ii \mathcal C_D\) 
with real
\(a,b,c,v\). If \(Q(z,u)\) is real, then \(ab=c\cdot v\). Since
\(b>\|v\|_2\), one
 has \(|a|\le\|c\|_2\), and therefore
\[
 Q(z,u)
 =a^2-\|c\|_2^2-(b^2-\|v\|_2^2)
 <0.
\]
Thus no factor of $P_M(z,u)$ in \eqref{eq:pm} vanishes on \(T_{\mathcal C_D}\). 

Finally,
for \(R=\sqrt{|z|^2+\|u\|_2^2}\), one has \(|Q(z,u)|\le R^2\), so
\[
 |P_M(z,u)|
 \le
 \prod_{k=1}^M\Big(1+\frac{R^2}{j_{\nu,k}^2}\Big)
 \le f_D(R)\le e^R.
\]

This   completes the proof. 
\end{proof}

\subsection{Geometric stability for wave operators}\label{sec:wave}
The wave operator for a bond has one negative square and \(D-1\) positive squares of directional derivatives, as in \eqref{eq:dirder}. The next result reduces the trace stability condition of Theorem~\ref{th:criterion} for this wave operator to a geometric condition on the directions. It suffices to test whether the image of a single Euclidean ball lies in the closed cone.

\begin{proposition}[Unit ball criterion]\label{pr:wave}
Let \(K\subset W=\R^m\) be a nonempty open convex cone with \(0\notin K\),
and let \(\overline K\) be its closure. Given \(v_0\in\overline K\) and
\(v_1,\ldots,v_k\in W\), define the wave operator
\begin{equation}\label{eq:wave}
  L=-\partial_{v_0}^2+\sum_{i=1}^k\partial_{v_i}^2 .
\end{equation}
Then, for every \(t\ge0\), the operator \(e^{tL}\) preserves \(K\)-stability
if and only if
\begin{equation}\label{eq:ball}
  v_0+\sum_{i=1}^k c_i v_i\in\overline K,
  \qquad  \forall  c\in\R^k,\ \|c\|_2\le1.
\end{equation}
\end{proposition}

\begin{proof}
Introduce the matrix
\[
  A=v_0v_0^\top-\sum_{i=1}^k v_i v_i^\top .
\]
By \eqref{eq:TA}, \(L=-\mathcal D_A\), hence \(e^{tL}=T_t^A\). By
Theorem~\ref{th:criterion}, the operator \(e^{tL}\) preserves \(K\)-stability
if and only if
\begin{equation}\label{eq:waveineq}
  \sum_{i=1}^k v_i^\top Bv_i
  \le v_0^\top Bv_0,
  \qquad \forall B\in\Q(K).
\end{equation}
It therefore suffices to show that \eqref{eq:ball} and \eqref{eq:waveineq}
are equivalent.

First, we prove \(\eqref{eq:ball}\Longrightarrow\eqref{eq:waveineq}\).
Assume \eqref{eq:ball}. Choose \(e\in K\), \(\delta>0\), and put
\(u=v_0+\delta e\). Then
\[
  u+\sum_{i=1}^k c_i v_i\in K,
  \qquad\|c\|_2\le1,
\]
because \(v_0+\sum_{i=1}^k c_i v_i\in\overline K\), \(\delta e\in K\), and
\(K+\overline K\subset K\). Indeed, if \(w_j\in K\) tends to
\(w\in\overline K\), then \(\delta e+w-w_j\in K\) for large \(j\) by
openness of \(K\), and adding \(w_j\) gives \(\delta e+w\in K\).

Fix \(B\in\Q(K)\) and set
\[
  r_i=u^\top Bv_i,\qquad r=(r_1,\ldots,r_k).
\]
By Lemma~\ref{le:quadratic}, \(y^\top Bw>0\) for all \(y,w\in K\).
Applying this with \(y=u\) and \(w=u+\sum_{i=1}^k c_i v_i\) gives
\[
  0<u^\top B\Big(u+\sum_{i=1}^k c_i v_i\Big)
   =u^\top Bu+c\cdot r,
   \qquad \|c\|_2\le1.
\]
The minimum over the closed unit ball is \(u^\top Bu-\|r\|_2\), so
\(u^\top Bu>\|r\|_2\). On the other hand, applying \eqref{eq:reverse} to
each \(v_i\) gives
\(
  (u^\top Bv_i)^2\ge (u^\top Bu)(v_i^\top Bv_i).
\)
Since \(u^\top Bu>0\), summing yields
\[
  \sum_{i=1}^k v_i^\top Bv_i
  \le \frac{\sum_{i=1}^k (u^\top Bv_i)^2}{u^\top Bu}
  =\frac{\|r\|_2^2}{u^\top Bu}
  <u^\top Bu.
\]
Letting \(\delta\downarrow 0\) and using continuity of the quadratic form
\(w\mapsto w^\top Bw\) proves \eqref{eq:waveineq}.

Secondly, we prove \(\eqref{eq:waveineq}\Longrightarrow\eqref{eq:ball}\).
Assume \eqref{eq:waveineq}. We use the dual characterization of a closed
convex cone in finite dimension.

\emph{Step 1: Positive linear functionals.}
Since \(K\) is a nonempty open convex cone with \(0\notin K\), the
separating hyperplane theorem \cite[Corollary~11.4.1]{Rockafellar} yields a
nonzero \(\ell\in W^*\)  (dual space) with \(\ell\ge0\) on \(K\), hence on \(\overline K\).
Moreover \(\ell>0\) on \(K\): if \(\ell(x_0)=0\) for some \(x_0\in K\), then
\(x_0\pm\varepsilon h\in K\) for all sufficiently small \(\varepsilon>0\)
and all \(\|h\|_2\le1\), whence \(\pm\varepsilon\ell(h)\ge0\), so
\(\ell=0\), a contradiction.

\emph{Step 2: Test matrix.}
Identify \(\ell\) with its Riesz vector and set \(B=\ell\ell^\top\). Then
\(z^\top Bz=(\ell(z))^2\), which is positive on \(K\) and nonzero on
\(W+\ii K\), so \(B\in\Q(K)\).

\emph{Step 3: Nonnegativity.}
Substituting \(B=\ell\ell^\top\) into \eqref{eq:waveineq} gives
\(
  \sum_{i=1}^k \ell(v_i)^2\le \ell(v_0)^2.
\)
Since \(v_0\in\overline K\) and \(\ell\ge0\) on \(\overline K\), we have
\(\ell(v_0)\ge0\). For \(\|c\|_2\le1\) and
\(p_c:=v_0+\sum_{i=1}^k c_i v_i\), the Cauchy--Schwarz inequality gives

\[
  \ell(p_c)
  =\ell(v_0)+\sum_i c_i\ell(v_i)
  \ge \ell(v_0)-\|c\|_2\big(\sum_i\ell(v_i)^2\big)^{1/2}
  \ge0.
\]
Thus \(\ell(p_c)\ge0\) for every nonzero real linear functional \(\ell\)
that is nonnegative on \(\overline K\), and for every \(\|c\|_2\le1\).

\emph{Step 4: Separation.}
Suppose \(p_c\notin\overline K\). Since \(\overline K\) is a closed convex
cone, the strong separation theorem
\cite[Corollary~11.4.1]{Rockafellar} gives a nonzero \(\ell\in W^*\) such
that
\[
  \ell(x)\ge0\quad(x\in\overline K),
  \qquad
  \ell(p_c)<0,
\]
contradicting Step~3. Hence \(p_c\in\overline K\) for all
\(\|c\|_2\le1\), which is exactly \eqref{eq:ball}.   
 \end{proof}

An important application of the unit ball criterion is the stability-preserving property of the graph differential operator.

\begin{lemma}\label{le:graphpres}
In the coordinates \((z_x,u_x) \in \mathbb R^{D}\) with  \(u_x=(u_x^1,\ldots,u_x^{D-1})\),
define  the graph differential operator by
\begin{equation} \label{D-operator}
  \mathcal D_G
  =\sum_{\{x,y\}\in E}J_{xy}
  \Big(
    (\partial_{z_x}+\partial_{z_y})^2
    -\sum_{i=1}^{D-1}
      (\partial_{u_x^i}+\partial_{u_y^i})^2
  \Big).
\end{equation}
Then, for every \(t\ge0\), the operator \(e^{-t\mathcal D_G}\)
preserves \(K_V\)-stability.
\end{lemma}

For each edge \(\{x,y\}\in E\), the embedding
\(L_{xy}:\mathbb C^D\to W_V\otimes\mathbb C\) is defined by
\begin{equation} \label{embedding}
  (L_{xy}w)_z=
  \begin{cases}
    w,& z\in\{x,y\},\\
    0,& z\notin\{x,y\}.
  \end{cases}
\end{equation}
Set
\begin{equation}  \label{A-operator}
  J_D=\operatorname{diag}(1,-1,\ldots,-1),
  \qquad
  A_{xy}=L_{xy}J_DL_{xy}^*, \qquad
  A_G=\sum_{\{x,y\}\in E}J_{xy}A_{xy},
\end{equation}
where \(L_{xy}^*\) is the adjoint of \(L_{xy}\) with respect to the
standard Euclidean inner product on \(W_V\).

\begin{proof}[Proof of Lemma \ref{le:graphpres}]
Recalling \eqref{embedding} and \eqref{A-operator}, we restrict \(L_{xy}\) to
\(\mathbb R^D\), thus viewing it as an embedding
\(L_{xy}:\mathbb R^D\to W_V\). Since   \(A_{xy}=L_{xy}J_DL_{xy}^*\) has the block form
\(\begin{psmallmatrix}J_D&J_D\\J_D&J_D\end{psmallmatrix}\) on the two
endpoints and vanishes elsewhere, the definition of  the differential operator 
gives
\[
  \mathcal D_{A_{xy}}
  =\sum_{a,b}(J_D)_{ab}
    (\partial_{x,a}+\partial_{y,a})
    (\partial_{x,b}+\partial_{y,b}),
\]
where
\[
  \partial_{x,1}:=\partial_{z_x},
  \qquad
  \partial_{x,a}:=\partial_{u_x^{a-1}}
  \quad(2\le a\le D).
\]
With \(J_D=\operatorname{diag}(1,-1,\ldots,-1)\) and the
coordinates \((z_x,u_x)\),  this is precisely
\[
  \mathcal D_{A_{xy}}
  =\big(\partial_{z_x}+\partial_{z_y}\big)^2
   -\sum_{i=1}^{D-1}
     \big(\partial_{u_x^i}+\partial_{u_y^i}\big)^2.
\]
For $A_G$ in  \eqref{A-operator},  linearity in \(A\) gives   
\[
 \mathcal D_G= \mathcal D_{A_G}
  =\sum_{\{x,y\}\in E}J_{xy}\mathcal D_{A_{xy}}.
\]

Let \(e_0,e_1,\ldots,e_{D-1}\) be the standard basis of \(\mathbb R^D\).
For any \(c=(c_1,\ldots,c_{D-1})\in\mathbb R^{D-1}\) with
\(\|c\|_2\le1\),
\[
  L_{xy}\Big(e_0+\sum_{i=1}^{D-1}c_i e_i\Big)
  =L_{xy}(1,c)
\]
has value \((1,c)\) at both endpoints \(x,y\) and value \(0\) elsewhere.
Since \(\|c\|_2\le1\), we have \((1,c)\in\overline{\mathcal C_D}\), and
also \(0\in\overline{\mathcal C_D}\). Hence,  we obtain from  
\(\overline{K_V}=(\overline{\mathcal C_D})^V\),
\[
  L_{xy}\Big(e_0+\sum_{i=1}^{D-1}c_i e_i\Big)\in\overline{K_V}.
\]
Thus the vectors \(L_{xy}e_0,L_{xy}e_1,\ldots,L_{xy}e_{D-1}\) satisfy
the unit-ball condition of Proposition~\ref{pr:wave}. 

For any  \(B\in\Q(K_V)\), 
applying  Proposition~\ref{pr:wave} to \(A_{xy}\), and then using Theorem~\ref{th:criterion}, we get 
\(
  \tr(A_{xy}B)\ge0.
\)
Since \(J_{xy}\ge0\),
\[
  \tr(A_GB)
  =\sum_{\{x,y\}\in E}J_{xy}\tr(A_{xy}B)\ge0.
\]
Therefore \(A_G\) satisfies the assumption of
Theorem~\ref{th:criterion}, and hence \(e^{-t\mathcal D_G}\) preserves
\(K_V\)-stability for every \(t\ge0\).
\end{proof}

\subsection{Gaussian integral representation}\label{sec:gauss}

Recalling \eqref{embedding}, \eqref{A-operator}, and the notation introduced there, let
\(e_0,e_1,\ldots,e_{D-1}\) be the standard basis of \(\mathbb R^D\).
Then
\begin{equation}\label{Dxy}
  \mathcal D_{A_{xy}}
  =\partial_{L_{xy}e_0}^2
   -\sum_{\alpha=1}^{D-1}\partial_{L_{xy}e_\alpha}^2 .
\end{equation}
For each edge \(\{x,y\}\in E\), let
\[
  g_{xy}=(g_{xy,0},g_{xy,1},\ldots,g_{xy,D-1})\in\mathbb R^D
\]
be independent standard real Gaussian vectors, and define
\begin{equation}\label{Lgauss}
  X=\sum_{\{x,y\}\in E}\sqrt{J_{xy}}\,
    L_{xy}\big(\ii g_{xy,0},g_{xy,1},\ldots,g_{xy,D-1}\big).
\end{equation}
Note that the same Gaussian vector \(g_{xy}\) is used at both endpoints of
each edge \(\{x,y\}\). This choice yields a coupled second-order
differential operator to which our conic stability criterion applies.

The following lemma provides two  Gaussian integral identities. The first is a standard Gaussian convolution
formula for polynomials; it expresses the Gaussian average via the
stability-preserving operator \eqref{D-operator}. The second is an edgewise
Hubbard--Stratonovich transform; it recovers the partition function
\eqref{eq:coords} in the spin representation
\(F_\varnothing(\xi)=\prod_{x\in V}\Phi_D(\xi_x)\). For the
Hubbard--Stratonovich transform in the \(O(n)\) model, see, e.g.,
\cite[Eq.~(17)]{BB19}.


\begin{lemma}\label{le:gauss} 
Let \(X\) be as in \eqref{Lgauss}. Then the following Gaussian integral
identities hold:
\begin{align} 
  \E\big[p(\xi+X)\big]
    &=\big(e^{-\frac{1}{2}\mathcal D_{G}}p\big)(\xi),\label{eq:polygauss}\\
  \E\big[F_\varnothing(\xi+X)\big]
    &=e^{C_G} F_G(\xi), \label{eq:spingauss}
\end{align}
where \(p\) is any  polynomial  on the complexification $W_V\otimes\mathbb C$,  and  $C_G=\sum_{\{x,y\}\in E} J_{xy}.$

\end{lemma}

 \begin{proof}
For \(\gamma\sim N(0,1)\), \(a\in\mathbb C\), and a vector \(v\), Taylor's
formula and \(\E[\gamma^{2r}]=(2r)!/(2^r r!)\), \(\E[\gamma^{2r+1}]=0\)
give
\[
  \E\big[p(\xi+a\gamma v)\big]
  =\sum_{r\ge0}\frac{a^{2r}}{2^r r!}\,\partial_v^{2r}p(\xi)
  =\big(e^{a^2\partial_v^2/2}p\big)(\xi),
\]
where the sum is finite. Applying this identity to each component of
\(g_{xy}\), using independence and commutativity of the derivatives, we
obtain
\[
  \E\big[p(\xi+X)\big]
  =\exp\!\Big(
    -\frac{1}{2}\sum_{\{x,y\}\in E}J_{xy}\mathcal D_{A_{xy}}
   \Big)p(\xi)
  =\big(e^{-\frac{1}{2}\mathcal D_{G}}p\big)(\xi),
\]
where we used \eqref{Dxy}. This proves \eqref{eq:polygauss}.

For \eqref{eq:spingauss}, write
\begin{equation}\label{Fkong}
  F_\varnothing(\xi+X)
  =\int_{(S^{D-1})^V}
    \exp\!\Big( \sum_{x\in V}
      \big[-\ii(z_x+X_x^1)\sigma_x^1
        +(u_x+X_x^\perp)\cdot\sigma_x^\perp\big]
    \Big)   \prod_{x\in V}\omega_D(\dd\sigma_x).\end{equation}
Note that \(L_{xy}\) places the same vector at the two endpoints \(x,y\)
and zero elsewhere. Hence, for a fixed edge \(\{x,y\}\), the first
component of \(X\) at each of \(x,y\) equals
\(\sqrt{J_{xy}}\,\ii g_{xy,0}\), while its perpendicular component
equals \(\sqrt{J_{xy}}\,  (g_{xy,1},\ldots,g_{xy,D-1}) \).   The contribution  to the exponent in \eqref{Fkong} is therefore   
\[\begin{aligned}
& \sum_{x\in V}
\big(-iz_x\sigma_x^1+u_x\cdot\sigma_x^\perp\big)+
\sum_{\{x,y\}\in E}
\sqrt{J_{xy}}\,g_{xy}\cdot(\sigma_x+\sigma_y).
\end{aligned}\]
Hence Fubini's theorem
allows us to integrate first in the Gaussian variables. For each edge 
\(\{x,y\}\), using \(\|\sigma_x+\sigma_y\|_2^2=2+2\sigma_x\cdot\sigma_y\), we get
\[
  e^{-J_{xy}}
  \E\!\left[
    \exp\!\left(\sqrt{J_{xy}}\,g_{xy}\cdot(\sigma_x+\sigma_y)\right)
  \right]
  =e^{J_{xy}\sigma_x\cdot\sigma_y}.
\]
  Multiplying over all
edges proves \eqref{eq:spingauss}.
\end{proof}

\subsection{Proof of Theorem~\ref{th:graph}}

 \begin{proof}[Proof of Theorem~\ref{th:graph}]  By construction of  $F_G(\xi)$ as in \eqref{eq:coords}, it suffices to show \(F_G\neq0\) on \(T_{K_V}\).

For \(M\ge1\), let \(P_M\) be the polynomials from Lemma~\ref{le:site},
and set
\begin{equation}\label{eq:approximants}
  p_M(\xi)=\prod_{x\in V}P_M(\xi_x),
  \qquad
  q_M(\xi)
  =e^{-C_G}\Big(e^{-\frac12\mathcal D_{G}}p_M\Big)(\xi).
\end{equation}
Each \(P_M\) is \(\mathcal C_D\)-stable, so \(p_M\) is \(K_V\)-stable.
 Since \(\mathcal D_{G}\) lowers degree by \(2\), the
leading homogeneous part of \(p_M\) is unchanged; hence
\(e^{-\frac12\mathcal D_{G}}p_M\not\equiv0\). By Lemma~\ref{le:graphpres}, \(e^{-\frac12\mathcal D_{G}}\) preserves
\(K_V\)-stability.,  so  \(q_M\) is
\(K_V\)-stable.

Since  \(M\to\infty\),  
\(P_M\to\Phi_D\) locally uniformly and
\[
  |P_M(z,u)|\le e^{\sqrt{|z|^2+\|u\|_2^2}}, 
\]
  \(p_M\to F_\varnothing\) locally uniformly, and for \(\xi\) in
a compact subset of the complex \(\xi\)-space,
\[
  |p_M(\xi+X)|
  \le \exp\!\bigl(\|\xi\|_V+\|X\|_V\bigr).
\]
 Therefore, using  the dominated convergence theorem  and
Lemma~\ref{le:gauss}, one has, locally uniformly in \(\xi\),
\[
  q_M(\xi)
  =e^{-C_G}\E\bigl[p_M(\xi+X)\bigr]
  \longrightarrow
  e^{-C_G}\E\bigl[F_\varnothing(\xi+X)\bigr]
  =F_G(\xi).
\]

It remains to note that \(F_G\not\equiv0\). Fix \(h>0\) and set
\(
  \xi_x=(\ii h,0), x\in V.
\)
Then \(\xi\in T_{K_V}\), and by \eqref{eq:coords},
\[
  F_G(\xi)=Z_G\bigl((h,0)_{x\in V}\bigr)>0,
\]
since the integrand in \eqref{eq:partition} is positive.

Thus \(F_G\) is a locally uniform limit of the \(K_V\)-stable polynomials
\(q_M\) on the connected tube \(T_{K_V}\), and \(F_G\not\equiv0\).
Hurwitz's theorem therefore implies \(F_G\neq0\) on \(T_{K_V}\). This
proves Theorem~\ref{th:graph}.
\end{proof}

\section{Applications}\label{sec:application}

\subsection{$D$-vector lattice models}
Let \(\mathbf n=(n_1,\ldots,n_d)\in\mathbb N^d\), and write
\([m]=\{1,\ldots,m\}\), \(\mathbb Z_m=\mathbb Z/m\mathbb Z\).
The non-periodic and periodic boxes are
\[
  \Lambda_{\mathbf n}^{\mathrm f}
  =[n_1]\times\cdots\times[n_d],
  \qquad
  \Lambda_{\mathbf n}^{\mathrm p}
  =\mathbb Z_{n_1}\times\cdots\times\mathbb Z_{n_d},
\]
with the  nearest-neighbor edge sets 
\[
  E_{\mathbf n}^{\mathrm f}
  =\bigl\{\{x,x+e_j\}:
    x\in\Lambda_{\mathbf n}^{\mathrm f},\
    1\le x_j<n_j,\
    1\le j\le d
  \bigr\},
\]
\[
  E_{\mathbf n}^{\mathrm p}
  =\bigl\{\{x,x+e_j\}:
    x\in\Lambda_{\mathbf n}^{\mathrm p},\
    1\le j\le d
  \bigr\},
\]
where \(e_j\) is the \(j\)-th standard basis vector.

  For a common field \(h\in\C\) and longitudinal magnetization
\(M(\sigma)=\sum_{x\in\Lambda_{\bn}}\sigma_x^1\), define
\begin{equation}\label{eq:lattice}
 Z_{\bn}(h,\bJ)=
 \int_{(S^{D-1})^{\Lambda_{\bn}}}
 \exp\!\bigg(\sum_{\{x,y\}\in E_{\bn}}J_{xy}\,\sigma_x\cdot\sigma_y
              +h\sum_{x\in\Lambda_{\bn}}\sigma_x^1\bigg)
 \prod_{x\in\Lambda_{\bn}}\omega_D(\dd\sigma_x).
\end{equation}
Here we omit the subscripts f and p.
\begin{corollary}[Lee--Yang circle theorem for classical rotors]\label{cor:lattice}
With free or  periodic boundary conditions,  for  \(J_{xy}\geq 0\)  and for every integer \(D\ge2\), every \(d\ge1\), 
\[
 \re h\ne0\quad\Longrightarrow\quad Z_{\bn}(h,\bJ)\ne0 .
\]\end{corollary}

\begin{proof} This is a special case of 
Theorem~\ref{th:graph}. \end{proof}


\subsection{$D$-vector  mean-field  models}

 Let
\[
  S=\sum_{i=1}^N\sigma_i,
  \qquad
  S_1=\sum_{i=1}^N\sigma_i^1,
\]
then the partition function of the \(D\)-vector mean-field   model is
\begin{equation}\label{eq:cw}
  Z_N(h)
  =\int_{(S^{D-1})^N}
    \exp\!\left(\frac{\beta}{2N}\|S\|_2^2+hS_1\right)
    \prod_{i=1}^N\omega_D(\dd\sigma_i),
  \qquad \beta\ge0.
\end{equation}
For \(D=1\), this is the classical Curie--Weiss model; see
\cite{Kabluchko25} for a recent introduction.

As in the single-spin Fourier transform \eqref{eq:bessel},
\begin{equation}\label{eq:cwphi}
  \Phi_D(w)
  =\int_{S^{D-1}}e^{w\sigma^1}\,\omega_D(\dd\sigma)
   =\sum_{m\ge0}\frac{(w^2/4)^m}{m!(D/2)_m}
   =\prod_{k=1}^\infty\left(1+\frac{w^2}{j_{\nu,k}^2}\right),
\end{equation}
where \((a)_m\) denotes the Pochhammer symbol.

\begin{theorem}[Lee--Yang theorem for the \(D\)-vector mean-field  model]\label{th:cwheat}
For every \(N,D\ge1\) and \(\beta\ge0\), all zeros of \(Z_N(h)\) are purely
imaginary. For \(u\ge0\), with \(\sqrt u\) the nonnegative square root,
\begin{equation}\label{eq:cwheat}
  Z_N(\ii\sqrt u)
  =e^{-(2\beta/N)\mathcal L}
    \big[\Phi_D(\ii\sqrt u)\big]^N,
  \qquad
  \mathcal L=u\,\partial_u^2+\frac{D}{2}\,\partial_u .
\end{equation}
Moreover, \(u\mapsto Z_N(\ii\sqrt u)\) is a locally uniform limit of
polynomials with positive real roots.
\end{theorem}

Although this is a very special case of Theorem~\ref{th:graph}, a short proof can be given that illustrates some of the key ideas in the general case.
For this, we need the following lemma; similar heat-flow evolutions have
been used to investigate the de Bruijn--Newman constant and the Riemann
hypothesis \cite{CSV94,RodgersTao20}.

\begin{lemma}[Preservation of positive simple roots]\label{le:posroot}
Let \(\alpha>0\) and \(\mathcal L_\alpha=u\partial_u^2+\alpha\partial_u\).
If all zeros of a nonzero real polynomial \(P(u)\) are positive, then for
every \(t>0\), the polynomial
\[
  Q_t=e^{-t\mathcal L_\alpha}P
\]
has only simple positive real zeros.
\end{lemma}

\begin{proof}
We prove the slightly stronger assertion in which the zeros of \(P\) are
allowed to lie in \([0,\infty)\), by induction on \(n=\deg P\),
simultaneously for all \(\alpha>0\).  Without loss
of generality, suppose that \(P\) is monic. Since \(\mathcal L_\alpha\)
lowers degree, \(Q_t\) remains monic of degree \(n\).

For \(n=1\), \(P=u-a\) evolves to \(u-a-\alpha t\), and the assertion holds.
Suppose \(n\ge2\). The identity
\[
  \partial_u\mathcal L_\alpha
  =\mathcal L_{\alpha+1}\partial_u
\]
gives
\[
  Q_t'=e^{-t\mathcal L_{\alpha+1}}P'.
\]
By Rolle's theorem, \(P'\) has only nonnegative real zeros. For \(t>0\),
the induction hypothesis gives \(n-1\) simple positive zeros of \(Q_t'\), denoted by $y_i(t)$, $1\le i<n$.
Adding the endpoint \(y_0(t)=0\), we write
\[
  0=y_0(t)<y_1(t)<\cdots<y_{n-1}(t).
\]
The critical points are smooth for \(t>0\) by the implicit function
theorem. Continuity of ordered roots extends them to \(t=0\). If
\(\lambda_1\le\cdots\le\lambda_n\) are the zeros of \(P\), counted with
multiplicity, then
\[
  \lambda_i\le y_i(0)\le\lambda_{i+1}
  \qquad(1\le i<n).
\]
Note that \(
  \operatorname{sgn}P(y_i(0))=(-1)^{n-i}\) when  
\(y_i(0)\in(\lambda_i,\lambda_{i+1})\),  
while \(P(y_i(0))=0\) when  \(y_i(0)\) coincides with some \(\lambda_j\), implying 
\(\lambda_i=\lambda_{i+1}=y_i(0)\). 
Hence
\[
  F_i(t):=(-1)^{n-i}Q_t(y_i(t))
  \quad\text{satisfies}\quad
  F_i(0)\ge0\qquad(0\le i<n).
\]

For \(1\le i<n\), the point \(y_i(t)\) is a zero of \(Q_t'\), so
\(
  Q_t'(y_i(t))=0.
\)
For \(t>0\), the chain rule and
\(\partial_tQ_t=-\mathcal L_\alpha Q_t\) give
\[
  \frac{d}{dt}Q_t(y_i(t))
  =-y_i(t)Q_t''(y_i(t))
  \qquad(1\le i<n).
\]
At the endpoint,
\[
  \partial_tQ_t(0)=-\alpha Q_t'(0).
\]
The factorization
\[
  Q_t'(u)=n\prod_{j=1}^{n-1}\bigl(u-y_j(t)\bigr)
\]
determines the signs of \(Q_t'(0)\) and \(Q_t''(y_i(t))\). Thus for every
\(t>0\),
\[
  0<F_i'(t)=
  \begin{cases}
    \alpha\,|Q_t'(0)|, & i=0,\\[2pt]
    y_i(t)\,|Q_t''(y_i(t))|, & 1\le i<n,
  \end{cases}
\]
which implies   \(F_i(t)>0\) for every \(t>0\) and every \(0\le i<n\).

Therefore
\[
  \operatorname{sgn} Q_t(y_i(t))
  =(-1)^{n-i},
  \qquad 0\le i<n.
\]
 Since \(Q_t\) is monic of degree \(n\), we also have
\(Q_t(R)>0\) for all sufficiently large \(R\), which is the sign opposite
to \(Q_t(y_{n-1}(t))<0\). Hence,  each of the \(n\) intervening open
intervals between 
\(n+1\) points
\[
  0,\quad y_1(t),\quad\ldots,\quad y_{n-1}(t),\quad R
\]
contains a zero. Since \(\deg Q_t=n\), all these zeros are
simple.
This proves the assertion for degree \(n\) and every \(\alpha>0\).

Together with the base cases \(n=1\), this completes the induction.
\end{proof}

\begin{proof}[Proof of Theorem \ref{th:cwheat}]
The proof replaces direct zero analysis by the preservation of positive
real-rootedness under the heat flow. It uses Lemma~\ref{le:posroot} on the
preservation of simple positive roots for real polynomials with positive
zeros, approximates the single-spin Fourier transform by Bessel-truncated
polynomials, and passes to the limit via Hurwitz's theorem.

\medskip
\noindent\textbf{Step 1: The heat representation.}
For independent reference spins,
\[
  \big[\Phi_D(\ii\|\mathbf y\|_2)\big]^N
  =\E\big[e^{\ii\mathbf y\cdot S}\big].
\]
Since
\[
  \Delta_{\mathbf y}e^{\ii\mathbf y\cdot S}
  =-\|S\|_2^2e^{\ii\mathbf y\cdot S},
\]
we have
\[
  e^{-(\beta/(2N))\Delta_{\mathbf y}}
  \E\big[e^{\ii\mathbf y\cdot S}\big]
  =\E\big[e^{\beta\|S\|_2^2/(2N)}e^{\ii\mathbf y\cdot S}\big]
  =Z_N(\ii \|\mathbf y\|_2).
\]
On functions depending only on \(u=\|\mathbf y\|^2\),
\[
  \Delta_{\mathbf y}=4\mathcal L,
  \qquad
  \mathcal L=u\,\partial_u^2+\frac D2\,\partial_u.
\]
This gives \eqref{eq:cwheat}.

\medskip
\noindent\textbf{Step 2: Truncation and limit passage.}
Truncate \(\big[\Phi_D(\ii\sqrt u)\big]^N\) as
\[
  P_K(u)=\prod_{k\le K}\Big(1-\frac{u}{j_{\nu,k}^2}\Big)^N .
\]
These polynomials have positive real roots, and their heat evolutions also
have only positive real roots by Lemma \ref{le:posroot}. Their coefficients alternate:
\[
  P_K(u)=\sum_m(-1)^m a_{K,m}u^m,
  \qquad a_{K,m}\ge0,
\]
and \(a_{K,m}\) increases with \(K\). Since
\(\mathcal L u^m=m(m-1+\frac D2 )u^{m-1}\) preserves the alternating sign pattern,
\[
  \left|\frac{(-t)^\ell}{\ell!}\mathcal L^\ell P_K(u)\right|
  \le
  \frac{t^\ell}{\ell!}\bigl(\mathcal L^\ell Q_K\bigr)(R),
  \qquad
  Q_K(u)=P_K(-u),\quad |u|\le R.
\]
Using \(\Delta_{\mathbf y}=4\mathcal L\) and
\(\Delta_{\mathbf y}e^{\ii\mathbf y\cdot S}
=-\|S\|_2^2e^{\ii\mathbf y\cdot S}\), we obtain
\[
  \sum_{\ell\ge0}\frac{(t/4)^\ell}{\ell!}
  \E\big[\|S\|_2^{2\ell}e^{\sqrt R\,S_1}\big]
  =\E\big[e^{t\|S\|_2^2/4}e^{\sqrt R\,S_1}\big]
  \le e^{tN^2/4+N\sqrt R}.
\]
This bound is independent of \(K\), so dominated convergence yields local
uniform convergence after applying the heat operator.

\medskip
\noindent\textbf{Step 3: Hurwitz's theorem.}
Since \(Z_N(0)>0\), the origin is not a zero. By Hurwitz's theorem, all
zeros of \(u\mapsto Z_N(\ii\sqrt u)\) lie in \(u>0\). Equivalently, all
zeros of \(Z_N(h)\) lie on the imaginary axis. This proves the Lee--Yang
property.
\end{proof}

 \section*{Statement of AI usage}
We developed the \(D\)-vector mean-field model earlier,  and used ChatGPT and
DeepSeek to assist with parts of the  arguments (especially Lemma~ \ref{le:local},  and
Proposition~\ref{pr:wave} ), technical details, proof simplification, and exposition.
The authors take full responsibility for the correctness of the results and
the proof.

\section*{Acknowledgments}
We would like to thank Jianping Jiang, Sihao Kong, Wei Wu, and Guangyi Zou
for valuable discussions on the road to the Lee--Yang circle theorem.  This work was
supported by the National Natural Science Foundation of China under Grant~ \#12371157.

\end{document}